\documentclass[11pt]{article}
\usepackage[letterpaper,margin=1.08in]{geometry}
\usepackage{amsmath,amssymb,amsthm,mathtools,bm,booktabs,graphicx}
\usepackage{tikz}
\usetikzlibrary{arrows.meta,positioning,fit}
\usepackage[numbers,sort&compress]{natbib}
\usepackage{fancyhdr}
\usepackage[colorlinks=true,linkcolor=blue!55!black,citecolor=blue!55!black,urlcolor=blue!55!black]{hyperref}
\newtheorem{theorem}{Theorem}[section]
\newtheorem{lemma}[theorem]{Lemma}
\newtheorem{corollary}[theorem]{Corollary}
\newtheorem{proposition}[theorem]{Proposition}
\theoremstyle{remark}
\newcommand{\E}{\mathbb E}\newcommand{\PP}{\mathbb P}\newcommand{\tr}{\operatorname{tr}}\newcommand{\Var}{\operatorname{Var}}\newcommand{\F}{\mathrm F}\newcommand{\OP}{O_{\mathbb P}}\newcommand{\oP}{o_{\mathbb P}}\newcommand{\asP}{\asymp_{\mathbb P}}\newcommand{\one}{\mathbf1}\newcommand{\diag}{\operatorname{diag}}\newcommand{\rank}{\operatorname{rank}}\newcommand{\norm}[1]{\lVert #1\rVert}
\allowdisplaybreaks[2]
\title{Spectral reduction of sample covariance matrices and applications to principal component analysis}
\author{Trung Hoa Dinh$^{1}$ \quad Cong Trinh Le$^{2}$ \quad Minh Toan Ho$^{3}$}
\date{}
\begin{document}
\maketitle
\begin{center}\small
$^{1}$Department of Mathematics and Statistics, Troy University, Troy, AL 36082, USA\\
\href{mailto:thdinh@troy.edu}{thdinh@troy.edu}\\[3pt]
$^{2}$Faculty of Mathematics and Statistics, Quy Nhon University, Quy Nhon Nam Ward, Gia Lai, Vietnam\\
\href{mailto:lecongtrinh@qnu.edu.vn}{lecongtrinh@qnu.edu.vn}\\[3pt]
$^{3}$Institute of Mathematics, Vietnam Academy of Science and Technology, Hanoi, Vietnam\\
\href{mailto:hmtoan@math.ac.vn}{hmtoan@math.ac.vn}
\end{center}
\begin{abstract}
We reduce the spectral analysis of sample covariance matrices to a leading block of bounded dimension. Under eighth-order moment conditions, the Schur complement is a scalar multiple of the sample leading block plus a remainder of order $\sqrt R/n$, where $R$ is the effective rank and $n$ the sample size. The estimate holds uniformly on a complex neighborhood of the separated leading spectrum, without independence between the two blocks or separation among the leading eigenvalues. As an application, we obtain matching probability bounds for the leading empirical eigenvector in the regime left open by Tran and Vu, under fourth-moment nondegeneracy and an effective-rank threshold. When $R=o(n)$, critical eigenvalue gaps have the same limits as those of a finite-dimensional sample block, yielding a test for equality of two leading Gaussian covariance eigenvalues. When additionally $R\to\infty$, a single population resolvent function determines the leading eigenvalue displacement, all principal-angle losses and excess reconstruction risk of the separated subspace.
\end{abstract}
\noindent\textit{Keywords:} effective rank; principal component analysis; reconstruction risk; sample covariance; Schur complement; spectral gaps.\\
\textit{MSC 2020:} 62H25, 62H12, 15A18, 60B20.

\section{Introduction}\label{sec:intro}
Let $X_1,\ldots,X_n$ be independent copies of a centered real random vector with covariance $M$. We work with known zero mean, so the sample covariance $\widehat M=n^{-1}\sum_{i=1}^n X_iX_i^\top$ is used to estimate the leading eigenvalues, eigenvectors and principal subspaces of $M$. These quantities serve different statistical purposes. Eigenvalues describe the amount of variation explained by principal components, eigenvectors specify individual directions, and spectral projectors determine the subspaces used for dimension reduction. Accurate low-dimensional reconstruction can coexist with inconsistent estimation of individual principal directions.

Classical asymptotic theory for principal component analysis (PCA) was developed by Anderson \cite{anderson}, including the case of eigenvalues of higher multiplicity. The Davis--Kahan theorem \cite{dk} relates the error of empirical spectral projectors to the perturbation norm and the separation of the population spectrum. In high dimensions, effective-rank concentration and spectral projector approximations were developed by Koltchinskii and Lounici \cite{klconc,klproj,klnew}. Relative perturbation estimates of Jirak and Wahl \cite{jw} provide finer bounds in terms of the local spectral structure. Their subsequent work \cite{jwboot} treats dimension-free distributional and bootstrap approximations for empirical spectral projectors. Sample eigenvalues and eigenvectors in spiked models were studied by Bai and Yao \cite{by,bygen} and Paul \cite{paul}. These works describe eigenvalue displacement, eigenvector inconsistency and Gaussian fluctuations within repeated spikes. We study the separation of the common effect of the complementary spectrum from the smaller perturbation governing the leading spectral gaps and directions.

Normalize $\norm M=1$ and write, in a population eigenbasis,
\[
 M=\begin{pmatrix}\Lambda&0\\0&V\end{pmatrix},\qquad
 \widehat M=\begin{pmatrix}S&D^\top\\D&C\end{pmatrix},\qquad
 aI_r\preceq\Lambda\preceq I_r,\quad 0\preceq V\preceq bI,\quad b<a.
\]
The dimension $r$ of the leading block is bounded, but the ambient dimension is unrestricted. We allow the gaps inside $\Lambda$ to vanish, or even to be zero. Write $R=\tr M$ for the effective rank. The eigenvalue equation above the complementary spectrum reduces to the Schur complement
\[
 H(z)=S+D^\top(zI-C)^{-1}D.
\]
A direct estimate of its second term generally gives order $R/n$. This may exceed both the spacing of the leading eigenvalues and the order $n^{-1/2}$ of the fluctuations of $S$. Such an estimate can therefore overstate the error in individual principal directions and leading eigenvalue gaps.

The matrix argument underlying the reduction is to remove a scalar component before estimating the perturbation of eigenspaces. Related uses of exact gap identities and matrix decompositions can be found in the log-spectral remainder formula for the Araki--Lieb--Thirring inequality of Dinh and Le \cite{dlalt} and the Schur multiplier and nonlinear pinching arguments for Heron--Wasserstein majorization of Dinh, Nguyen and Vuong \cite{dnvheron}. Here we estimate the norm of a remainder with no sign restriction using random quadratic forms. Section~\ref{subsec:centered} derives an exact centered Gram-resolvent identity and computes its Gaussian second moment to obtain the two scales $R/n$ and $\sqrt R/n$. The general reduction allows dependence between the leading and complementary blocks.

Our main result identifies the scalar part of this correction. On a fixed complex neighborhood of $[a,1]$, with probability tending to one when $R=o(n)$,
\begin{equation}\label{introred}
 \begin{gathered}H(z)=c_n(z)\{S+E_n(z)\},\qquad
 c_n(z)=\left(1-\frac1n\tr[V(zI-C)^{-1}]\right)^{-1},\\
 \sup_z\norm{E_n(z)}=\OP(\sqrt R/n).\end{gathered}
\end{equation}
The same order holds for each fixed derivative on smaller neighborhoods. The proof uses conditional quadratic-form estimates after deleting one observation, and a second deletion to control the covariance of centered cross terms. The resulting estimate is valid for finite samples and allows dependence between the two blocks of each observation.

As $R$ grows, the remainder has a scale smaller than that of the scalar correction by a factor $R^{-1/2}$. Positive scalar multiplication preserves eigenspaces. The scalar transformation
\[
 f_n(z)=z c_n(z)^{-1}
\]
has a derivative that differs from one by $\OP(R/n)$ on the leading interval. Thus eigenvalue differences can be substantially more accurate than individual eigenvalues. In particular, in the critical regime of gaps of order $n^{-1/2}$, the common displacement can be larger than the gaps themselves, while the error in transferring the gaps is $o_{\mathbb P}(n^{-1/2})$.

\begin{figure}[!ht]
\centering
\resizebox{\linewidth}{!}{%
\begin{tikzpicture}[>=Latex, node distance=7mm, every node/.style={font=\small},
 main/.style={draw=blue!45!black,fill=blue!4,rounded corners=2pt,align=center,minimum height=10mm,text width=11.8cm},
 sub/.style={draw=black!55,fill=black!2,rounded corners=2pt,align=center,text width=3.65cm,minimum height=20mm},
 foot/.style={draw=black!55,rounded corners=2pt,align=center,text width=11.8cm,minimum height=10mm}]
 \node[main] (h) {$H(z)=c_n(z)\{S+E_n(z)\}$ \quad with \quad $\sup_z\|E_n(z)\|=O_{\mathbb P}(\sqrt R/n)$};
 \node[main,below=of h] (p) {Population resolvent function $\displaystyle\Phi_n(z)=n^{-1}\tr[V(zI-V)^{-1}]$};
 \node[sub,below=10mm of p.south,xshift=-4.2cm] (l) {Eigenvalue shift\\[2pt] $\ell\Phi_n(\ell)$\\Critical gap transfer};
 \node[sub,below=10mm of p.south] (m) {Subspace loss\\[2pt] $-\ell\Phi_n'(\ell)$\\for each squared sine};
 \node[sub,below=10mm of p.south,xshift=4.2cm] (r) {Reconstruction risk\\[2pt] $r\ell\Phi_n(\ell)$\\for the whole cluster};
 \draw[->] (h)--(p); \draw[->] (p.south)-| (l.north);\draw[->] (p.south)--(m.north);\draw[->] (p.south)-| (r.north);
 \node[foot,below=8mm of m] (f) {Further consequence of the reduction: leading eigenvector bounds, consistency and critical laws (Tran--Vu's question).};
 \draw[->] (h.west) -- ++(-.24,0) |- (f.west);
\end{tikzpicture}}
\caption{The scalar reduction and its statistical consequences. The displayed leading terms refer to a separated cluster tending to $\ell$, with $R\to\infty$ and $R=o(n)$. Gap transfer uses the random transformation $f_n$.}\label{fig:scheme}
\end{figure}
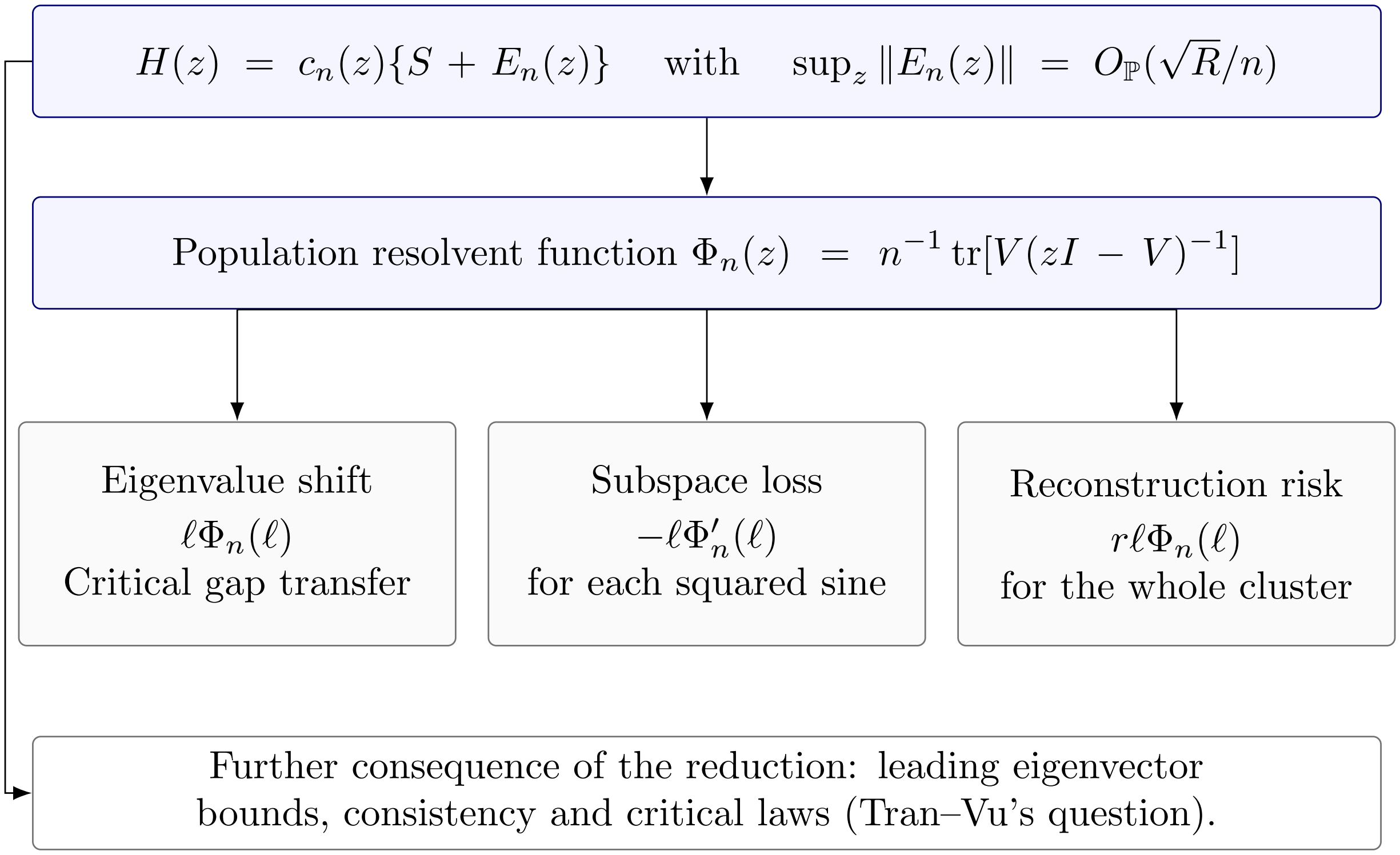

Eigenvalue displacement, principal-subspace loss and reconstruction risk are related through the same population resolvent function. Define the population function
\begin{equation}\label{introPhi}
 \Phi_n(z)=\frac1n\tr[V(zI-V)^{-1}],\qquad z>b.
\end{equation}
For a separated leading block tending to a common eigenvalue $\ell>b$ (equal to $1$ under our normalization), the leading displacement is $\ell\Phi_n(\ell)$, the squared sines of its principal angles are asymptotic to $-\ell\Phi_n'(\ell)$, and the excess reconstruction risk of the entire cluster is asymptotic to $r\ell\Phi_n(\ell)$. These assertions concern a growing effective rank $R\to\infty$ with $R=o(n)$. More generally, for a separated leading block with possibly different eigenvalues $\lambda_j$, the corresponding diagonal coefficients are $-\lambda_j\Phi_n'(\lambda_j)$ and $\lambda_j\Phi_n(\lambda_j)$. The former determine the unordered principal-angle losses; the latter sum to the leading reconstruction risk. The relation follows from the resolvent identity and its derivative. Figure~\ref{fig:scheme} summarizes the results.

We apply the reduction in four settings. First, for the model of eight-wise independent standardized sub-Gaussian coordinates considered by Tran and Vu \cite{tv}, we address their open question in Section 5.7. With $\delta=1-\lambda_2$, the leading projector loss has matching probability bounds at scale $\min\{1,(R/n+1/(n\delta^2))^{1/2}\}$ under a fourth-moment nondegeneracy condition and an effective-rank threshold. The constants depend on the size of the leading block. We also establish a necessary and sufficient consistency criterion for bounded leading-block size without the nondegeneracy condition. A rotated Rademacher example explains why the deterministic matching bounds cannot hold at the same prescribed probability levels for every distribution in the critical regime. The bounds concern the empirical PCA estimator.

Second, we show that critical eigenvalue gaps have the same joint limit as those of the finite-dimensional sample block. Weak identification of principal directions has been studied by Paindaveine, Remy and Verdebout \cite{prv}. Tests for principal eigenvalues and directions in divergent-spike models have also been studied \cite{tests}. Our result concerns gaps within one nearly repeated cluster and holds throughout the regime $R=o(n)$, including $R/\sqrt n\to\infty$. A direct consequence is a Gaussian test for equality of the two leading eigenvalues, with an explicit local power function. The uncorrected sample gap has the classical two-dimensional Gaussian eigenvalue-spacing limit under the null.

Third, we derive simultaneous asymptotic formulas for all principal angles of the separated leading subspace. The formulas hold for arbitrary internal gaps, including repeated eigenvalues. They complement the spectral projector concentration and normal approximation results of \cite{klproj,klnew} by identifying the leading losses in probability.

Fourth, we obtain an expansion of excess reconstruction risk that separates the contribution of the leading block from that of the complementary spectrum. Nonasymptotic excess-risk bounds were established by Rei\ss{} and Wahl \cite{rw}; El Hanchi, Erdogdu and Maddison \cite{hem} derive distributional results for reconstruction loss by a geometric analysis of PCA. Our expansion is adapted to triangular arrays with vanishing gaps and growing effective rank. In particular, the reconstruction risk can converge to its optimum despite inconsistency of the first empirical principal direction. Thus the sample size needed for a small reconstruction error can be lower than that needed for consistent estimation of the first direction.

The remainder of the paper is organized as follows. Section~\ref{sec:reduction} first explains the scalar and centered remainder decomposition, then establishes the moment and covariance estimates and proves the spectral reduction theorem. Section~\ref{sec:leading} applies the reduction to leading eigenvector estimation, including the question of Tran and Vu and degenerate critical models. Section~\ref{sec:gaps} treats spectral gaps and multiplicity testing. Section~\ref{sec:subspace} determines the leading losses of principal subspaces. Section~\ref{sec:risk} studies reconstruction risk and its relation to the same scalar resolvent function. Section~\ref{sec:examples} gives examples illustrating the different regimes.

\section{A uniform spectral reduction}\label{sec:reduction}
Throughout, the coordinates of $Y$ are real, $\E Y=0$ and $\E YY^\top=I$. The observations are independent copies of $M^{1/2}Y$. Assume that, uniformly in dimension, for some $h,Q\ge1$,
\begin{equation}\label{mom}
 \E|u^\top Y|^8\le h\norm u^8,\qquad
 \E|Y^\top W Y-\tr W|^4\le Q\norm W_\F^4
\end{equation}
for real vectors $u$ and real symmetric matrices $W$. These are the assumptions for the reduction itself. Later, where fourth-moment identities are used, we specialize to eight-wise independent standardized coordinates satisfying $\E\exp(Y_j^2/K)\le2$. The moment assumptions allow dependence in the population eigenbasis. All unspecified constants below depend only on the indicated moment bounds, $r$ and the fixed separation parameters. For asymptotic statements we consider arbitrary triangular arrays with these constants uniformly bounded; $r$ is fixed or bounded.

In the population basis write a single observation as $(a_i^\top,b_i^\top)^\top$. Thus $\E a_i a_i^\top=\Lambda$, $\E b_i b_i^\top=V$, and $\E b_i a_i^\top=0$. Define $S=n^{-1}\sum a_i a_i^\top$, $D=n^{-1}\sum b_i a_i^\top$, $C=n^{-1}\sum b_i b_i^\top$, $t=R/n$, and $M=\diag(\Lambda,V)$ as in the introduction. All norms without a subscript are operator or Euclidean norms, as appropriate. We use $\|\cdot\|_{L^2(\F)}=(\E\|\cdot\|_\F^2)^{1/2}$.

\subsection{Scalar correction and centered remainder}\label{subsec:centered}
The following identity explains why a direct norm estimate of the Schur correction can be too large for eigenvector estimation. Put
\[
 A_n=n^{-1/2}[a_1\ \cdots\ a_n],\qquad
 B_n=n^{-1/2}[b_1\ \cdots\ b_n],\qquad
 K_z=B_n^\top(zI-C)^{-1}B_n.
\]
Then $S=A_nA_n^\top$, $C=B_nB_n^\top$ and $D=B_nA_n^\top$. For real $z>\|C\|$, set
\[
 \alpha_z=n^{-1}\tr K_z,\qquad K_z^\circ=K_z-\alpha_z I_n.
\]
The trace of $K_z^\circ$ is zero and the Schur complement satisfies the exact identity
\begin{equation}\label{gramcenter}
 H(z)=(1+\alpha_z)S+\Delta_z,\qquad
 \Delta_z=A_nK_z^\circ A_n^\top.
\end{equation}
Since $K_z\succeq0$, we have $1+\alpha_z>0$. Hence $H(z)$ and $S+(1+\alpha_z)^{-1}\Delta_z$ have the same eigenspaces. For instance, if $S=\diag(1,1-\delta)$ and $\Delta_z$ has zero diagonal and off-diagonal entry $\varepsilon$, the leading direction forms an angle $\theta$ with the first coordinate, where
\[
 \tan(2\theta)=\frac{2\varepsilon}{(1+\alpha_z)\delta},\qquad |\theta|<\pi/4
\]
for $\delta>0$. Only the off-diagonal remainder produces a rotation in this example.

For Gaussian observations the blocks $A_n$ and $B_n$ are independent, and the remainder in \eqref{gramcenter} has a particularly simple conditional second moment.
\begin{proposition}\label{prop:gausscenter}
Suppose the observations are Gaussian. Conditional on $B_n$, for real $z>\|C\|$,
\begin{equation}\label{wickcenter}
 \E[\Delta_z\mid B_n]=0,\qquad
 \E[\|\Delta_z\|_\F^2\mid B_n]
 =\frac{(\tr\Lambda)^2+\tr(\Lambda^2)}{n^2}\tr[(K_z^\circ)^2].
\end{equation}
Moreover,
\begin{equation}\label{gramtraces}
 \tr K_z=\tr[C(zI-C)^{-1}],\qquad
 \tr[(K_z^\circ)^2]=\tr[C^2(zI-C)^{-2}]-\frac{(\tr K_z)^2}{n}.
\end{equation}
\end{proposition}
\begin{proof}
Given $B_n$, write $A_n=n^{-1/2}\Lambda^{1/2}G$, where the entries of $G$ are independent standard real Gaussian variables. For a fixed real symmetric matrix $T$ of trace zero, Wick's formula gives
\[
 \E[(GTG^\top)_{ij}]=0,\qquad
 \E[(GTG^\top)_{ij}(GTG^\top)_{kl}]
 =(\delta_{ik}\delta_{jl}+\delta_{il}\delta_{jk})\tr(T^2),
\]
where the symbols $\delta_{ij}$ are Kronecker deltas. Since $\Lambda$ is diagonal, summing the second moments with weights $\lambda_i\lambda_j/n^2$ proves \eqref{wickcenter}. Cyclicity of the trace and $B_nB_n^\top=C$ give the two identities in \eqref{gramtraces}.
\end{proof}

For $r$ bounded and $z-\|C\|$ bounded below by a positive constant, \eqref{gramtraces} yields
\[
 0\le\alpha_z\le\frac{\tr C}{n(z-\|C\|)},\qquad
 0\le\tr[(K_z^\circ)^2]\le\frac{\|C\|\tr C}{(z-\|C\|)^2}.
\]
Since $\E\tr C=\tr V\le R$, on events where $\|C\|$ is bounded and the resolvent is separated from the spectrum, the scalar correction is $\OP(R/n)$ and the conditional root-mean-square norm of the remainder is $\OP(\sqrt R/n)$. Conditional Markov's inequality gives the same latter order in probability for $\Delta_z$. The difference between the two orders arises from a trace and a squared Hilbert--Schmidt norm, respectively.

The following example shows that the conditional root-mean-square order is sharp for this centered remainder. Take $V=vI_d$ with fixed $0<v<a$, $d\to\infty$ and $d=o(n)$. For a fixed real $z>v$, the Gaussian sample covariance of the complementary block satisfies $\|C-vI_d\|=\oP(1)$ by the covariance theorem of Srivastava and Vershynin \cite{sv}. Therefore $z>\|C\|$ with probability tending to one, and \eqref{gramtraces} gives
\[
 \alpha_z=(1+\oP(1))\frac dn\frac{v}{z-v},\qquad
 \tr[(K_z^\circ)^2]=(1+\oP(1))d\frac{v^2}{(z-v)^2}.
\]
Here the subtracted trace-square term is $\OP(d^2/n)=\oP(d)$. Substitution into \eqref{wickcenter}, using $aI_r\preceq\Lambda\preceq I_r$ and $R\asymp d$, shows that the conditional root-mean-square Frobenius norm has order $\sqrt R/n$. If $r\ge2$, even an off-diagonal entry $\Delta_{z,ij}$, $i\ne j$, has conditional variance $\lambda_i\lambda_j\tr[(K_z^\circ)^2]/n^2$; this fluctuation is not a scalar correction to the diagonal population block.

Identity \eqref{gramcenter} holds for dependent blocks, for which the conditional mean in \eqref{wickcenter} may be nonzero. For the general moment model, we use the scalar coefficient $c_n(z)=[1-n^{-1}\tr(V(zI-C)^{-1})]^{-1}$ and estimate $E_n(z)=c_n(z)^{-1}H(z)-S$ by deleting observations. The Gaussian calculation establishes conditional mean-square sharpness for the trace-centered remainder $\Delta_z$. The following theorem establishes the uniform bound for $E_n(z)$ under \eqref{mom}.

\subsection{Moment estimates and the reduction theorem}

\begin{lemma}\label{lem:mom}
The eight-wise independent model satisfies \eqref{mom} with $h=8^8(1+48K^4)$ and $Q=4096h^2$. For positive semidefinite $W$, $\E(Y^\top W Y)^4\le h(\tr W)^4$. For any orthogonal projection $P$ of rank $k>0$,
\begin{equation}\label{sr} \PP(Y^\top P Y>s)\le 16Q/s^2\quad(s>16Qk).\end{equation}
The last two assertions also hold under \eqref{mom} alone.
\end{lemma}
\begin{proof}
Polynomial moments of degree at most eight agree with those of independent coordinates with the same marginals. In the expansion of $(u^\top Y)^8$, any partition of the eight positions containing a singleton contributes zero. For a partition with block sizes $m_j\ge2$, the sum over distinct indices of absolute coefficient products is at most $\prod_j\sum_i |u_i|^{m_j}\le1$ if $\norm u=1$. H\"older's inequality bounds the marginal moment product by $1+48K^4$. There are 715 partitions without singletons, and in particular fewer than $8^8$ partitions. This proves the first bound. All lower absolute moments of unit linear forms up to order eight are bounded by $h$.

For the second bound it suffices to work with independent coordinates. The centered diagonal sum has fourth moment at most $(16h+3h^2)\norm W_\F^4$, by independence. For the off-diagonal sum take a random subset $I$ by independent fair inclusion of each index. The sum is four times the mean, over $I$, of $\sum_{i\in I,j\notin I}W_{ij}Y_iY_j$. Conditional on the coordinates outside $I$, the fourth moment of this bilinear form is at most $h\|W_{I,I^c}Y_{I^c}\|^4$ in conditional expectation. Minkowski's inequality in $L^2$ applied to the squared norm gives $\E\|W_{I,I^c}Y_{I^c}\|^4\le h\|W_{I,I^c}\|_\F^4$. Jensen's inequality in $I$ and $(x+y)^4\le8(x^4+y^4)$ give the stated $Q$. The positive quadratic-form bound follows from Minkowski's inequality in $L^4$ and the spectral decomposition. Finally Markov's inequality applied to the centered projection form gives $Qk^2/(s-k)^4\le16Q/s^2$ in the stated range.
\end{proof}

\begin{lemma}\label{lem:edge}
Let $W\succeq0$, $w=\|W\|$ and $\widehat W=n^{-1}\sum W^{1/2}Y_iY_i^\top W^{1/2}$. There is a constant $A=A(Q)$ such that, for $0<s<1$,
\begin{equation}\label{edge}\E\|\widehat W\|\le (1+s)w+As^{-3}\tr W/n.\end{equation}
If $w\le1$, $\tr W\le R$, and $\eta>0$, then
\begin{equation}\label{tail}\PP(\|\widehat W\|>w+\eta)\le\eta^{-1}(s+As^{-3}t+\sqrt{h/n}).\end{equation}
In particular $\|\widehat M-M\|=\oP(1)$ whenever $t\to0$.
\end{lemma}
\begin{proof}
By \eqref{sr}, every orthogonal projection of $Y$ satisfies the strong regularity condition of Srivastava and Vershynin \cite[Theorems 1.1, 3.1--3.2]{sv} with uniform constants and exponent one. Their upper-edge argument gives $\E\|n^{-1}\sum P Y_iY_i^\top P\|\le1+s+As^{-3}k/n$ on a $k$-dimensional projection space. Apply it to the spectral projections of $W$. In the sample space, with $Y_{\rm data}=[Y_1\ \cdots\ Y_n]$,
\[
 n^{-1}Y_{\rm data}^\top W Y_{\rm data}=\int_0^w n^{-1}Y_{\rm data}^\top\one_{(x,\infty)}(W)Y_{\rm data}\,dx.
\]
Taking norms and expectations and using the integral of the projection ranks proves \eqref{edge}. The Rayleigh quotient of $\widehat W$ along a top population direction has mean $w$ and variance at most $hw^2/n$, so $\E(w-\|\widehat W\|)_+\le w\sqrt{h/n}$. This proves \eqref{tail}.

For norm consistency, split $M$ at a fixed level $\alpha>0$. Above that level the dimension is at most $R/\alpha=o(n)$, and the covariance theorem of \cite{sv} applies to the isotropic projected observations. Below it, \eqref{edge} with $s=1/2$ bounds the expected norm by $3\alpha/2+8At$. The norm of the cross block of a positive semidefinite matrix is bounded by the geometric mean of the norms of its diagonal blocks. Let $n\to\infty$ and then $\alpha\downarrow0$.
\end{proof}

\begin{theorem}[Spectral reduction]\label{thm:red}
Suppose \eqref{mom} holds and $0\le b<a\le1$ with $a-b$ fixed. There are bounded open complex neighborhoods $\Omega_0\supset\overline{\Omega_1}\supset[a,1]$, a good event $\mathcal G$ and constants $t_0,B>0$, depending only on $a,b,h,Q$ and $r$, such that, for $t\le t_0$,
\[
 \PP(\mathcal G^c)\le B t^{1/4},\qquad
 \E\left[\one_{\mathcal G}\sup_{z\in\Omega_1}\|E_n(z)\|\right]\le B\frac{\sqrt R}{n}.
\]
Here on $\mathcal G$, $H(z)=S+D^\top(zI-C)^{-1}D$, $m(z)=n^{-1}\tr[V(zI-C)^{-1}]$, and $E_n(z)=(1-m(z))H(z)-S$ are analytic on $\Omega_0$, and $|m(z)|\le1/2$ there. For real $z\in\Omega_0$, $z>\|C\|$ and $c_n(z)=(1-m(z))^{-1}>0$. On each smaller neighborhood compactly contained in $\Omega_1$, the same expectation bound holds for every fixed derivative of $E_n$, with a constant also depending on the derivative and the neighborhood.
\end{theorem}
\begin{proof}
Write $g=a-b$, choose $\eta=g/8$, and let $\Omega_0=\{z:\operatorname{dist}(z,[a,1])<2\eta\}$, $\Omega_1=\{z:\operatorname{dist}(z,[a,1])<\eta\}$. We shall use also the closed neighborhood of radius $3\eta$ in the estimates. Take $\mathcal G=\{\|C\|\le b+\eta\}$. By \eqref{tail} with $s=t^{1/4}$, $\PP(\mathcal G^c)\le B t^{1/4}$, since $R\ge1$. On the larger closed neighborhood the resolvents of $C$ and every matrix obtained by deleting observations are bounded by $(g-4\eta)^{-1}$. Also $|m(z)|\le C_g t$, so we restrict $t_0$ to ensure $|m|\le1/2$ there.

The elementary moment estimates
\begin{equation}\label{SD}\E\|S-\Lambda\|_\F^2\le hr^2/n,\qquad \E\|D\|_\F^2\le hrR/n\end{equation}
follow by expanding the independent observation sums and using Cauchy--Schwarz. The second estimate holds for sums with observations deleted, retaining normalization $1/n$. Write $C_i,D_i$ for deletion of observation $i$, and $C_{ij},D_{ij}$ for deletion of $i,j$. Put $R_i(z)=(zI-C_i)^{-1}$ and $q_i=n^{-1}b_i^\top R_i(z)b_i$ on $\mathcal G$. The rank-one inverse formula gives the exact identity
\begin{equation}\label{loo} H(z)=\frac1n\sum_i\frac{a_i a_i^\top+a_i b_i^\top R_i(z)D_i}{1-q_i(z)}.\end{equation}
Indeed, expand $D^\top(zI-C)^{-1}D$ by its leftmost sum and use $D=D_i+b_i a_i^\top/n$. On $\mathcal G$, $|(1-q_i)^{-1}|=|1+b_i^\top(zI-C)^{-1}b_i/n|\le C_g$, since $b_i b_i^\top/n\preceq C$.

To make unconditional moment estimates, choose a smooth compactly supported function $\chi$ equal to one on $[0,b+\eta]$, supported in $(-1,b+2\eta)$, and set $F_z(x)=\chi(x)/(z-x)$ on its support and zero elsewhere. For $z$ in the larger closed neighborhood, the denominator on the support is bounded away from zero. The sup norm and the Fourier integral $(2\pi)^{-1}\int |u|\,|\widehat F_z(u)|\,du$ are bounded by a constant $F_g$, uniformly in $z$. This follows by integration by parts three times. For Hermitian matrices $A,B$, the identity
\[
 e^{iu(A+B)}-e^{iuA}=i\int_0^u e^{i(u-v)(A+B)}B e^{ivA}\,dv
\]
implies $\|F_z(A+B)-F_z(A)\|_1\le F_g\|B\|_1$, where $\|\cdot\|_1$ is the trace norm. We also use this identity on vectors below. On $\mathcal G$ the truncated functions equal the genuine resolvents.

Set $Z_i=a_i b_i^\top F_z(C_i)D_i$ and $Z_i^{(j)}=a_i b_i^\top F_z(C_{ij})D_{ij}$. Conditional on the observations other than $i$, both are centered. Consequently for $i\ne j$,
\begin{equation}\label{cross}\E\langle Z_i,Z_j\rangle_\F=\E\langle Z_i-Z_i^{(j)},Z_j-Z_j^{(i)}\rangle_\F.\end{equation}
For example, $Z_i^{(j)}$ is measurable with respect to the observations other than $j$, whereas $Z_j$ is conditionally centered. The remaining terms vanish by the same argument or by conditioning on all observations except $i,j$.

For deterministic rectangular $U$ (also complex), \eqref{mom} and Cauchy--Schwarz give, with constants depending on $h$,
\[
 \E\|a_i\|^2\|b_i^\top U\|^2\le C_h r\|U\|_\F^2,\qquad
 \E\|b_i\|^2\|b_i^\top U\|^2\le C_h R\|U\|_\F^2.
\]
These follow by summing the bounds for real linear forms, with real and imaginary parts treated separately. In particular $\|Z_i\|_{L^2(\F)}\le C_{h,g} r\sqrt{R/n}$. For the difference inside $Z_i-Z_i^{(j)}$, write
\[
 F_z(C_i)D_i-F_z(C_{ij})D_{ij}
 =n^{-1}F_z(C_i)b_j a_j^\top+[F_z(C_i)-F_z(C_{ij})]D_{ij}.
\]
The first term has $L^2(\F)$ norm at most $C_{h,g}\sqrt{rR}/n$. In the second, apply the Fourier identity with $B=b_jb_j^\top/n$; the factor $e^{ivC_{ij}}D_{ij}$ is independent of $b_j$. The preceding second moment bound and Minkowski's inequality in $L^2$ give $C_{h,g}\sqrt R\|D_{ij}\|_{L^2(\F)}/n$. For $t\le1$, the sum is bounded by $C_{h,g}\sqrt{rR}/n$. Conditioning on all observations other than $i$ now gives $\|Z_i-Z_i^{(j)}\|_{L^2(\F)}\le C_{h,g}r\sqrt R/n$. Expanding the square of the average using \eqref{cross},
\begin{equation}\label{avgZ}\Big\|n^{-1}\sum_i Z_i\Big\|_{L^2(\F)}\le C_{h,g,r}\sqrt R/n.\end{equation}

For $q_i^0=n^{-1}b_i^\top F_z(C_i)b_i$ and $m_i^0=n^{-1}\tr[VF_z(C_i)]$, conditional quadratic-form estimates from \eqref{mom} give $\|q_i^0-m_i^0\|_{L^2}\le C_{Q,g}\sqrt R/n$. Indeed the pulled-back quadratic-form matrix has Frobenius norm bounded by $F_g\sqrt{\|V\|\tr V}$; use its real and imaginary parts. The trace-norm estimate gives
\[
 \left\|m_i^0-n^{-1}\tr[VF_z(C)]\right\|_{L^2}\le C_{h,g}R/n^2.
\]
On $\mathcal G$, $q_i^0=q_i$ and the latter trace equals $m$. Hence $|(1-q_i)^{-1}-c_n(z)|\le C_g|q_i-m|$. The $L^2(\F)$ norm of $a_i a_i^\top+Z_i$ is bounded by $C_{h,g,r}$, so \eqref{loo}, Cauchy--Schwarz and \eqref{avgZ} yield
\[
 \E[\one_{\mathcal G}\|H(z)-c_n(z)S\|]\le C_{h,Q,g,r}\sqrt R/n.
\]
Here $R/n^2\le\sqrt R/n$ for $t\le1$. Multiplication by $c_n^{-1}$ gives the corresponding pointwise bound for $E_n$. On $\mathcal G$, Cauchy's formula on the boundary of the neighborhood of radius $3\eta$ bounds the supremum on $\Omega_1$ by a constant times the boundary integral of the norm. The event is independent of $z$, so integration of the pointwise expectation proves the assertion. Derivatives follow by Cauchy's formula on smaller neighborhoods.
\end{proof}

The following consequences record the deterministic part of the reduction. They will also be used at the upper edge when the leading and complementary blocks are separated from $1$ but not from each other.
\begin{proposition}\label{prop:conseq}
Under Theorem~\ref{thm:red}, if $t\to0$, then uniformly on a fixed smaller real neighborhood of $[a,1]$,
\begin{align}
 f_n(z)&=z(1-m(z)),& f_n'(z)&=1+n^{-1}\tr[VC(zI-C)^{-2}]=1+\OP(t),\label{f}\\
 D^\top(zI-C)^{-1}D&=\Phi_n(z)\Lambda+\oP(t),\label{disp}\\
 D^\top(zI-C)^{-2}D&=-\Phi_n'(z)\Lambda+\oP(t),\label{leak}
\end{align}
where the last two estimates assume also $R\to\infty$.
\end{proposition}
\begin{proof}
The derivative identity follows by differentiating $f_n$ and using $z(zI-C)^{-2}-(zI-C)^{-1}=C(zI-C)^{-2}$. The trace is nonnegative on the real neighborhood and is bounded by a constant times $R/n$ on $\mathcal G$. By Lemma~\ref{lem:edge}, $\|C-V\|=\oP(1)$. Resolvent identities therefore give $m-\Phi_n=\oP(t)$ and $m'-\Phi_n'=\oP(t)$ uniformly. Also $c_n-1=m+O_{\mathbb P}(t^2)$, $c_n'=m'/(1-m)^2$, and $S=\Lambda+\OP(n^{-1/2})$. In \eqref{introred} the error and its derivative are $\OP(\sqrt R/n)=\oP(t)$. Subtracting $S$ and differentiating the identity prove \eqref{disp} and \eqref{leak}.
\end{proof}

\section{Leading eigenvectors}\label{sec:leading}
In this section assume the eight-wise independent model of Lemma~\ref{lem:mom}, $\lambda_1=1>\lambda_2$, and let $r=\#\{j:\lambda_j>1/2\}$, the convention of Tran and Vu \cite{tv}. Write $\delta=1-\lambda_2$, $L=\|\widehat u_1\widehat u_1^\top-u_1u_1^\top\|$, and $\omega_{ij}=\Var[(u_i^\top Y)(u_j^\top Y)]$. A leading unit eigenvector is selected by any measurable rule in case of ties. For this choice of $r$, the separation at the bottom of $\Lambda$ may vanish. The proof of Theorem~\ref{thm:red} uses only $\|V\|\le b$, $\|\Lambda\|\le1$ and $a>b$ for the resolvent interval, independently of the smallest eigenvalue of $\Lambda$. We may therefore use it with $a=7/8$, $b=1/2$ near the upper edge. For sufficiently small $t$, the event that the top sample eigenvalue $\mu$ lies in that interval's smaller neighborhood has probability at least $1-B't^{1/4}$ by Lemma~\ref{lem:edge} and the lower Rayleigh bound. Increase $B'$ if necessary to include failure of $\mathcal G$.

On this event the leading sample vector has coordinates $(x,y)$ with $x\ne0$ and
\begin{equation}\label{xy} H(\mu)x=\mu x,\qquad y=(\mu I-C)^{-1}Dx.\end{equation}
The Schur complement of $\mu I-\widehat M\succeq0$ is positive semidefinite and singular. Thus $w=x/\|x\|$ is a leading eigenvector of $S+E_n(\mu)=\Lambda+F$, where $F=S-\Lambda+E_n(\mu)$. With $\ell^2=1-|w_1|^2$, $q=\|y\|^2/\|x\|^2$, we have
\begin{equation}\label{Lrel}L^2=\frac{\ell^2+q}{1+q},\qquad \ell\le L\le \ell+C\|D\|.\end{equation}
For each $\epsilon>0$, the reduction and \eqref{SD} give constants $J_\epsilon\ge1$, $\tau_\epsilon>0$ depending only on $K,r,\epsilon$, such that for $t\le\tau_\epsilon$, on an event $A_\epsilon$ of probability at least $1-\epsilon$,
\begin{equation}\label{event}\begin{aligned}\|S-\Lambda\|&\le J_\epsilon/\sqrt n,& \|D\|&\le J_\epsilon\sqrt t,\\ \|E_n(\mu)\|&\le J_\epsilon\sqrt R/n,& \|F\|&\le2J_\epsilon/\sqrt n.\end{aligned}
\end{equation}
Here and below the event includes the validity of \eqref{xy} with resolvent bounded by a fixed constant. For example, sufficient choices are
\[\tau_\epsilon\le\min\{t_0,1,(\epsilon/(4B'))^4\},\qquad J_\epsilon\ge\max\{1,\sqrt{4hr^2/\epsilon},\sqrt{4hr/\epsilon},4B/\epsilon\}.\]
These restrictions on $t$ are independent of the eigenvalue gap.

\begin{theorem}[Matching probability bounds]\label{thm:tv}
Put $a_n=\min\{1,\sqrt{t+1/(n\delta^2)}\}$. For every $0<\epsilon<1$ there is $C_\epsilon=C(K,r,\epsilon)$ such that for every $n$,
\[\PP(L\le C_\epsilon a_n)\ge1-\epsilon.\]
If $\omega_{12}\ge\omega_*>0$ whenever $\delta<1/2$, there are $c_*,R_*>0$ depending only on $K,r,\omega_*$ such that for $R\ge R_*$,
\[\PP(L\ge c_*a_n)\ge1/16.\]
No condition of order $n\gtrsim R/\delta$ is required. In addition, without nondegeneracy, for all $t>0$ and $B_1>0$,
\begin{equation}\label{large}\PP(1-L^2>2B_1/t)\le B_1^{-1}+4Q/(nR).\end{equation}
\end{theorem}
\begin{proof}
On $A_\epsilon$ the eigenvector equation or the sin-angle bound gives $\ell\le\min(1,2\|F\|/\delta)$ for $r\ge2$ (the bound is trivial if $\|F\|\ge\delta/2$); for $r=1$, $\ell=0$. Thus \eqref{Lrel} proves the upper bound for small $t$, and for $t>\tau_\epsilon$ the bound follows from $L\le1$ by increasing $C_\epsilon$.

For the complementary contribution let $p_i=u_1^\top Y_i$, $b_i=T Y_i$, so $TT^\top=V$, $Tu_1=0$ and $De_1=n^{-1}\sum_i b_i p_i$. The fourth-moment identity gives
\begin{equation}\label{Gamma}\Gamma=\E[b_i p_i^2b_i^\top]=V+T\diag\big((\E Y_j^4-3)u_{1j}^2\big)T^\top.\end{equation}
In particular $|\tr\Gamma-\tr V|\le h+3$, $\|\Gamma\|\le h$, and $\E\|b_ip_i\|^4\le hR^2$ by Cauchy--Schwarz and Lemma~\ref{lem:mom}. Expanding the squared norm of a sum of independent centered vectors yields
\begin{align}\E\|De_1\|^2&=\tr\Gamma/n,\notag\\
\Var(\|De_1\|^2)&=\frac{\Var(\|b_i p_i\|^2)}{n^3}+\frac{2(n-1)\tr\Gamma^2}{n^3}\le \frac{hR^2}{n^3}+\frac{2h^2R}{n^2}.\label{varD}
\end{align}
If $R\ge4(r+h+3)$, Chebyshev gives
\begin{equation}\label{Dlow}\PP(\|De_1\|<\sqrt t/2)\le16h/n+32h^2/R.\end{equation}
For every positive semidefinite $\widehat M$, $\|(I-u_1u_1^\top)\widehat M u_1\|\le \mu L$: apply $\widehat M-\mu I$ to the component of $u_1$ orthogonal to $\widehat u_1$. Thus $\|De_1\|\le\mu L$. Lemma~\ref{lem:edge} gives $\E\mu\le B_0(1+t)$ for $B_0=2+8A$. Fix $T_0\ge\max(256,128Q)$. When $t<T_0$, taking $R$ sufficiently large ensures $n\ge R/T_0$ and makes \eqref{Dlow} at most $1/32$. Markov's inequality gives $\PP(\mu>32B_0(1+T_0))\le1/32$. Consequently
\begin{equation}\label{compLow}\PP(L\ge c_F\sqrt t)\ge15/16,\qquad c_F=[64B_0(1+T_0)]^{-1}.\end{equation}
For all $t$, $\rank\widehat M\le n$ gives $1-L^2\le n u_1^\top\widehat M u_1/\tr\widehat M$ on $\tr\widehat M>0$. The numerator's Rayleigh quotient has mean 1 and $\Var(\tr\widehat M)\le QR/n$ by \eqref{mom}. Markov and Chebyshev prove \eqref{large}. For $t\ge T_0$, use $B_1=32$ to obtain $L\ge1/2$ with probability at least $15/16$.

It remains to consider small $t$ and $\delta<1/2$. Put $v=\min(1,\omega_*)/2$ and $e=1/64$. The variance $\sigma^2$ of a summand in $S_{21}$ is $\lambda_2\omega_{12}\ge v$; its fourth moment is at most $h$. For $n\ge h/v^2$, $\E S_{21}^4\le4\sigma^4/n^2$. Paley--Zygmund applied to $S_{21}^2$ gives $\PP(|S_{21}|\ge\sqrt v/(2\sqrt n))\ge9/64$. On intersection with $A_e$, for $t\le\tau_*:=\min(\tau_e,v/(16J_e^2))$, $|F_{21}|\ge\sqrt v/(4\sqrt n)$. The second row of the leading eigenvector equation and Weyl's inequality give
\begin{equation}\label{rowineq}|F_{21}|\,|w_1|\le(\delta+2\|F\|)\ell.\end{equation}
If $|w_1|<1/2$ then $\ell>\sqrt3/2$; otherwise \eqref{rowineq} gives $\ell\ge c_I\min(1,1/(\sqrt n\delta))$ with $c_I=\sqrt v/[8(1+4J_e)]$. This event has probability at least $1/8$. Combining with \eqref{compLow} according to which deterministic scale is larger gives the desired lower bound. When $\tau_*<t<T_0$, \eqref{compLow} suffices since $a_n\le1$. When $\delta\ge1/2$, $a_n\le\sqrt{5t}$. For clarity, sufficient choices are $R_*\ge\max(4(r+h+3),2048h^2,T_0\max(1024h,h/v^2,1))$ and $c_*\le\min(c_F\sqrt{\tau_*},c_F/3,c_I/2,1/2)$. This proves the theorem.
\end{proof}

The nondegeneracy assumption depends on fourth moments. Gaussian coordinates give $\omega_{12}=1$ in any population basis. More generally, the fourth-moment identity implies $\omega_{12}\ge\omega_*$ if $\min_j\E Y_j^4\ge1+2\omega_*$: the sum $\sum_j u_{1j}^2u_{2j}^2$ is at most $1/2$ for orthogonal unit vectors. Theorem~\ref{thm:tv} in particular addresses Section 5.7 of \cite{tv} when $r/\delta<R$, $n\le R/\delta$, with the threshold and dependence of constants as stated. The constants may depend on $r$.

\subsection{Weighted finite-sample bounds}
Define $s_w^2=n^{-1}\sum_{j=2}^r \lambda_j\omega_{1j}/(1-\lambda_j)^2$ and $a_w=\sqrt{t+s_w^2}$. An empty sum is zero.
\begin{corollary}\label{cor:weighted}
For each $\epsilon>0$, there are constants $\tau,C,J>0$ depending only on $K,r,\epsilon$ such that $t\le\tau$, $\sqrt n\delta\ge J$ imply $\PP(L\le C a_w)\ge1-\epsilon$. There are also $\tau',J',R',c>0$ depending only on $K,r$ such that if $t\le\tau'$, $\sqrt n\delta\ge J'$, $R\delta\ge r$ and $R\ge R'$, then $\PP(L\ge c a_w)\ge1/16$. No lower bound on $\omega_{12}$ is required.
\end{corollary}
\begin{proof}
Use \eqref{event} with error probability $\alpha=\epsilon/2$ or $e=1/64$. Let $I=\{2,\ldots,r\}$, $G_0=\diag(1-\lambda_j:j\in I)$, $g_0=G_0^{-1}S_{I,1}$ and $v_0=w_I/w_1$. If $\sqrt n\delta\ge8J_\alpha$, then $\ell\le1/2$, and the eigenvector equation gives
\[
 (I+G_0^{-1}Q_0)v_0=g_0+G_0^{-1}E_n(\mu)_{I,1},\qquad
 Q_0=(\lambda_{\max}(\Lambda+F)-1)I-F_{I,I}.
\]
The operator norm of $G_0^{-1}Q_0$ is at most $1/2$ and the last vector on the right has norm at most $\sqrt t/8$. Therefore $\frac12(\|g_0\|-\sqrt t/8)_+\le L\le2\|g_0\|+C J_\alpha\sqrt t$. The empty case follows directly from \eqref{Lrel}. Since $\E\|g_0\|^2=s_w^2$, Markov proves the upper bound. For the lower bound, if $s_w^2\le16rt$, use \eqref{compLow}. Otherwise some $j\in I$ satisfies $v_j/(ng_j^2)\ge s_w^2/(r-1)$, where $v_j=\lambda_j\omega_{1j}$ and $g_j=1-\lambda_j$. In particular $v_j>16R g_j^2\ge16rg_j$ by $R\delta\ge r$. Taking $\sqrt n\delta\ge\sqrt h$ ensures $nv_j^2\ge h$. The same fourth-moment and Paley--Zygmund argument as above gives $\PP(\|g_0\|\ge s_w/(2\sqrt r))\ge9/64$. This threshold exceeds $2\sqrt t$. Intersection with $A_e$ proves the lower bound at the stated scale.
\end{proof}

\subsection{Critical limits and consistency}
The following arguments apply to triangular arrays. For the remainder of this section assume $n,R\to\infty$ with $r,K$ bounded. We write $Z_n\asP a_n$ for tightness of both nonnegative ratios $Z_n/a_n$ and $a_n/Z_n$ (the reciprocal is infinite at zero).
\begin{lemma}\label{lem:simple}
Let $G$ be a centered symmetric Gaussian matrix, possibly with singular entry covariance. If for each orthonormal pair $p,q$,
\[\Var(p^\top Gp-q^\top Gq)+4\Var(p^\top Gq)>0,\]
then $A+G$ has simple spectrum almost surely for every fixed symmetric $A$.
\end{lemma}
\begin{proof}
Let $\mathcal L$ be the linear support of $G$. If every matrix of $A+\mathcal L$ has repeated eigenvalues, choose one with the maximal number of distinct eigenvalues. For a repeated eigenspace with projector $P$, the compression $PKP$ must be scalar on that eigenspace for every $K\in\mathcal L$: otherwise first-order eigenvalue splitting in direction $K$ increases the number of distinct eigenvalues. The splitting follows, for example, by eliminating the separated complementary block at spectral parameter $\lambda+s\zeta$ and dividing by $s$, which gives the pencil $PKP-\zeta I+O(s)$. An orthonormal pair in the repeated eigenspace contradicts the variance condition. Thus some matrix in the affine support is simple. The discriminant is a nonzero polynomial on that support and its zero set is Gaussian-null.
\end{proof}
\begin{theorem}\label{thm:critical}
Suppose $t\to0$. Along a subsequence take $r$ constant and $\sqrt n(1-\lambda_j)\to\gamma_j\in[0,\infty]$. Let $I=\{j\le r:\gamma_j<\infty\}$. On a further subsequence let the covariance of the vector of standardized score products $(u_i^\top Y)(u_j^\top Y)$, $i,j\in I$, converge, and let $G_I$ be the centered symmetric Gaussian matrix with the limiting entry covariance. Then
\begin{equation}\label{critical}L^2\ \Rightarrow\ 1-e_1^\top P_{\max}(G_I-\diag(\gamma_j:j\in I))e_1.\end{equation}
The top projector in the limit is almost surely unique. If $g_S$ is the gap between the two largest eigenvalues of $S$, with $g_S=\infty$ for $r=1$, then $(\sqrt n g_S)^{-1}=\OP(1)$.
\end{theorem}
\begin{proof}
The reduction gives $\sqrt n E_n(\mu)=\oP(1)$ and \eqref{SD} gives $\|D\|=\OP(\sqrt t)$. The triangular-array central limit theorem for $\sqrt n(S_{I,I}-\Lambda_{I,I})$ follows by Cram\'er--Wold and Lyapunov, since fourth moments of score products are uniformly bounded. Directions of zero limiting variance follow by Chebyshev. The population variances of the standardized scores are one. For an orthonormal pair in the finite block, with corresponding score forms $\xi,\zeta$,
\[\Var(\xi^2-\zeta^2)+4\Var(\xi\zeta)=\E(\xi^2+\zeta^2)^2\ge4.\]
This passes to the limiting covariance, so Lemma~\ref{lem:simple} applies. In the scaled matrix $\sqrt n(S+E_n(\mu)-I_r)$, the $I$ block converges to the displayed Gaussian shift, the cross block is tight, and the top eigenvalue of the complementary block tends to $-\infty$ in probability. The leading eigenvalue is tight by the Rayleigh lower bound on $I$ and the block-diagonal upper bound plus the cross norm. Block elimination then makes its complementary eigenvector component $\oP(1)$ and adds an $\oP(1)$ perturbation to the finite block. The largest eigenvalue of the latter differs from the full largest eigenvalue by $\oP(1)$, since the latter is at least the former and the eliminated correction tends to zero. Simplicity and continuity of the top projector yield \eqref{critical}, using \eqref{Lrel}. Applying the same argument to $\sqrt n(S-I_r)$ and its first two eigenpairs gives convergence of the first two eigenvalues to those of the finite block when $|I|\ge2$: min--max gives the lower bounds and eliminated eigenvectors remain orthogonal. If $|I|=1$, min--max on $e_1^\perp$ gives divergence of the second scaled eigenvalue to $-\infty$. Every subsequence admits the stated further subsequence, proving reciprocal tightness of the scaled gap.
\end{proof}
\begin{corollary}\label{cor:consistency}
Without nondegeneracy,
\[L\xrightarrow{\mathbb P}0\quad\Longleftrightarrow\quad R=o(n)\ \text{and}\ \sqrt n\delta\to\infty.\]
If $t\to\infty$, $1-L^2=\OP(t^{-1})$; if $t$ is bounded above and away from zero, $L\asP1$. Under a uniform positive lower bound on $\omega_{12}$ along subsequences with $\delta\to0$, $L\asP a_n$.
\end{corollary}
\begin{proof}
For large $t$ use \eqref{large}. For bounded positive $t$, \eqref{varD} implies $\|De_1\|^2/t\to1$ in probability since $R,n\to\infty$, and $\mu=\OP(1+t)$. Thus consistency requires $t\to0$, and sufficiency follows from Theorem~\ref{thm:tv}. If the scaled population gap fails to diverge, pass to the critical limit with $2\in I$. If some off-diagonal $G_{j1}$ has positive variance then $e_1$ is not an eigenvector almost surely. Otherwise it is an eigenvector, but $\Var(G_{11}-G_{22})\ge4$, and the event $G_{22}-\gamma_2>G_{11}$ has positive probability. The limiting loss is not concentrated at zero. For the final claim, when $t\to0$ and $\delta\to0$, the CLT along further subsequences makes $|\sqrt n F_{21}|$ reciprocal-tight under nondegeneracy, and $\sqrt n\|F\|$ is tight. Inequality \eqref{rowineq} therefore gives the lower scale $\min(1,1/(\sqrt n\delta))$ in reciprocal-tight form. The complementary lower scale follows from \eqref{varD} and the bound on $\mu$. For $\delta$ bounded away from zero the latter dominates. Combine with the upper bounds and the subsequence principle.
\end{proof}
\begin{corollary}\label{cor:random}
If $t\to0$, and $L_S=\|P_{\max}(S)-e_1e_1^\top\|$ for an arbitrary rank-one top projector in case of ties, then
\[ |L-L_S|=\OP(\sqrt t),\qquad L\asP\sqrt{L_S^2+t}.\]
\end{corollary}
\begin{proof}
By Theorem~\ref{thm:critical}, the gap of $S$ has reciprocal-tight scaled size. Davis--Kahan applied to $S+E_n(\mu)$ and $S$ gives projector distance $\OP(\sqrt t)$. The full vector differs from its normalized leading block in projector distance $\sqrt{q/(1+q)}=\OP(\sqrt t)$ by \eqref{Lrel}. The triangle inequality and the complementary lower scale from \eqref{varD} prove both statements.
\end{proof}
\begin{theorem}[Separated directions]\label{thm:weighted}
Suppose $t\to0$ and $\sqrt n\delta\to\infty$. Put $b_n=-\Phi_n'(1)$, $a_{w,n}^2=s_w^2+b_n$, and $\Delta=\widehat M-M$. With the sign chosen so $u_1^\top\widehat u_1\ge0$,
\begin{align}
 (I-u_1u_1^\top)\widehat u_1-\sum_{j\ne1}\frac{u_j^\top\Delta u_1}{1-\lambda_j}u_j&=\oP(a_{w,n}),\label{firstorder}\\
 L^2&=\sum_{j=2}^r\frac{|u_j^\top\Delta u_1|^2}{(1-\lambda_j)^2}+b_n+\oP(a_{w,n}^2).\label{weightedexp}
\end{align}
If also $R\delta\ge c_0>0$, then $L\asP a_{w,n}$.
\end{theorem}
\begin{proof}
As in Corollary~\ref{cor:weighted}, normalize the first coordinate to one and solve for $v_0=w_I/w_1$. Now $\|G_0^{-1}Q_0\|=\oP(1)$, the right-side error is $\OP(\sqrt R/(n\delta))=\oP(\sqrt t)$, and $\E\|g_0\|^2=s_w^2$. Hence $v_0=g_0+\oP(a_{w,n})$. The complementary coordinates are $(\mu I-C)^{-1}D(e_1+v_0)$, which differ from $(I-V)^{-1}De_1$ by $\oP(a_{w,n})$ using norm consistency and \eqref{SD}. The norm squared of the latter equals $b_n+\oP(t)$ by applying \eqref{Gamma}--\eqref{varD} with $T$ replaced by $(I-V)^{-1}T$; its covariance trace differs from $nb_n$ by $O(1)$ and its operator norm is bounded. Since $b_n\asymp t$, normalization has error $\OP(a_{w,n}^3)=\oP(a_{w,n})$. This proves the expansions. If $s_w^2=O(b_n)$ the complementary term proves reciprocal tightness. Otherwise along a subsequence $s_w^2/b_n\to\infty$, some $j$ has $v_j/(ng_j^2)\ge s_w^2/(r-1)$ as above. Then $v_j\gg Rg_j^2\ge c_0 g_j\ge c_0\delta$, so $nv_j^2\to\infty$. Lyapunov gives $S_{j1}/\sqrt{v_j/n}\Rightarrow N(0,1)$ and the corresponding term of \eqref{weightedexp} gives the lower scale. The upper scale follows from the mean of $\|g_0\|^2$ and the expansion. The subsequence argument completes the proof.
\end{proof}

\section{Critical eigenvalue gaps and multiplicity testing}\label{sec:gaps}
Return to the general moment model \eqref{mom} and the separated leading block $aI_r\preceq\Lambda\preceq I_r$, $\|V\|\le b<a$. Let $s_1\ge\cdots\ge s_r$ be the eigenvalues of $S$, and $\mu_1\ge\cdots\ge\mu_r$ the leading sample eigenvalues. We retain $t\to0$; the moment and separation constants are uniform. The following statement applies without any restriction on the internal gaps.
\begin{theorem}[Eigenvalue transfer]\label{thm:transfer}
Uniformly for $i,j\le r$,
\begin{align}
 f_n(\mu_j)-s_j&=\OP(\sqrt R/n),\label{transfer}\\
 (\mu_i-\mu_j)-(s_i-s_j)&=\OP\big(\sqrt R/n+t|s_i-s_j|\big).\label{gaptransfer}
\end{align}
In the second formula the meaning is a bound by a tight random multiple of the indicated nonnegative random scale. If additionally $R\to\infty$, then
\begin{equation}\label{shift}\mu_j-s_j=\lambda_j\Phi_n(\lambda_j)+\oP(t).\end{equation}
\end{theorem}
\begin{proof}
Norm consistency puts all the $\mu_j$ in the real neighborhood of the leading interval and above $\|C\|$ with probability tending to one. For such a real $z$, congruence by block elimination shows that $\widehat M-zI$ has the same inertia as the direct sum of $C-zI$ and $H(z)-zI$. Multiplying the latter by the positive scalar $1-m(z)$ gives $S+E_n(z)-f_n(z)I$. At $z=\mu_j$, the numbers of strictly positive and of zero eigenvalues, with multiplicity, show that $f_n(\mu_j)$ is the $j$-th eigenvalue of $S+E_n(\mu_j)$. Weyl's inequality and Theorem~\ref{thm:red} prove \eqref{transfer}. By \eqref{f}, $1\le f_n'\le 1+C t$ on the interval, on the good event. Subtract two instances of \eqref{transfer} and apply the mean-value theorem to get \eqref{gaptransfer}. Finally, $\mu_j=\lambda_j+\oP(1)$ and $m(z)=\Phi_n(z)+\oP(t)$ uniformly, while $\Phi_n$ and its derivative are $O(t)$ there. The identity $\mu_j-s_j=\mu_j m(\mu_j)+\OP(\sqrt R/n)$ proves \eqref{shift}.
\end{proof}

The transformation $f_n$ depends on the population complementary covariance and serves as an analytical device. Equation \eqref{transfer} controls the error below the fluctuation scale even when the error in \eqref{shift} is larger. The sample gaps themselves are observable.
\begin{corollary}[Critical gaps]\label{cor:gaps}
Suppose that $\lambda_{j,n}=\ell_n(1-\gamma_j/\sqrt n+o(n^{-1/2}))$ for $1\le j\le r$, with $\ell_n$ bounded away from zero and infinity and fixed ordered $\gamma_j$, and that the covariance of standardized score products converges. Let $G$ be the symmetric Gaussian limit with this entry covariance, and let $\Gamma=\diag(\gamma_1,\ldots,\gamma_r)$. Then
\[
 \frac{\sqrt n}{\ell_n}(\mu_j-\mu_r)_{j<r}\Rightarrow
 (\lambda_j(G-\Gamma)-\lambda_r(G-\Gamma))_{j<r}.
\]
This holds for $R=o(n)$, including $R/\sqrt n\to\infty$.
\end{corollary}
\begin{proof}
By the finite-dimensional triangular-array CLT as in Theorem~\ref{thm:critical}, $\sqrt n(S/\ell_n-I_r)\Rightarrow G-\Gamma$. Ordered eigenvalues are continuous, irrespective of multiplicity. Thus the gaps of $S$ are $\OP(n^{-1/2})$, and \eqref{gaptransfer} gives the result since $\sqrt{R/n}\to0$.
\end{proof}

Consider the Gaussian model. Assume that $r=2$, that the third and remaining population eigenvalues are bounded away from the two leading ones in relative units, and that $R=o(n)$. We test the null hypothesis $H_0:\lambda_1=\lambda_2$ using
\begin{equation}\label{teststat} T_n=\sqrt n\frac{\mu_1-\mu_2}{(\mu_1+\mu_2)/2},\end{equation}
with an arbitrary value if the denominator vanishes. The event of a vanishing denominator has probability tending to zero. The Gaussian standardized score products yield the limiting matrix
\[
 G=\begin{pmatrix}\sqrt2 Z_{11}&Z_{12}\\ Z_{12}&\sqrt2 Z_{22}\end{pmatrix},
\]
where the three variables are independent standard normals. Its eigenvalue gap after adding $\diag(0,-\gamma)$ is $\sqrt{(2Z_1+\gamma)^2+4Z_2^2}$ for independent standard normals $Z_1,Z_2$. By Corollary~\ref{cor:gaps} and norm consistency,
\begin{equation}\label{testlaw}\frac{T_n^2}{4}\Rightarrow \chi_2^2(\gamma^2/4)\qquad\text{if }\quad \sqrt n(1-\lambda_2/\lambda_1)\to\gamma.\end{equation}
Here $\chi_2^2(\kappa)$ is the noncentral chi-square law with two degrees of freedom and noncentrality $\kappa$. At $\gamma=0$ it is central. Rejecting for $T_n>\sqrt{-8\log\alpha}$ gives asymptotic size $\alpha$ and local power $\PP\{\chi_2^2(\gamma^2/4)>-2\log\alpha\}$. For example, the threshold at level $0.05$ is approximately $4.8955$. If the relative gap tends to zero but its product with $\sqrt n$ diverges, the test is consistent by Weyl for $S$ and \eqref{gaptransfer}; the same conclusion holds for a fixed positive relative gap under the external separation. The statistic uses only the two leading sample eigenvalues. The stated calibration applies to Gaussian observations. For non-Gaussian observations, Corollary~\ref{cor:gaps} describes the limiting distribution through the covariance of score products, which must be accounted for separately in inference.

\section{Principal angles of separated subspaces}\label{sec:subspace}
Let $P$ project onto the population leading block and $\widehat P$ onto the top $r$ sample eigenvectors. Under the general moment model and external separation of Section~\ref{sec:gaps}, define
\[
 B_j=-\lambda_j\Phi_n'(\lambda_j)=\frac{\lambda_j}{n}\tr[V(\lambda_j I-V)^{-2}],\qquad
 A_j=\lambda_j\Phi_n(\lambda_j).
\]
For bounded $r$, $R\to\infty$ and $t\to0$, both coefficients are comparable to $t$, with constants depending on the fixed separation parameters. They are nonincreasing functions of the population eigenvalue.
\begin{theorem}[Simultaneous principal-angle losses]\label{thm:angles}
Suppose $R\to\infty$ and $R=o(n)$. Let $\beta_1\ge\cdots\ge\beta_r$ be the ordered squared sines of the principal angles between $P$ and $\widehat P$ and let $B_{(1)}\ge\cdots\ge B_{(r)}$ be the rearrangement of $B_j$. Then
\begin{equation}\label{angles}\max_{j\le r}|\beta_j-B_{(j)}|=\oP(t).\end{equation}
In particular $\|\widehat P-P\|^2=\max_j B_j+\oP(t)$ and $\|\widehat P-P\|_\F^2=2\sum_j B_j+\oP(t)$. If all the leading population eigenvalues tend to $1$, then each squared sine is $-\Phi_n'(1)(1+\oP(1))$ uniformly over the $r$ angles. The result allows repeated leading eigenvalues and vanishing interaction variances.
\end{theorem}
\begin{proof}
Choose orthonormal sample leading vectors $(x_j^\top,y_j^\top)^\top$ and collect them in the columns of $X$ and $Y_0$, respectively. With probability tending to one the eigenvalue equations give $y_j=(\mu_j I-C)^{-1}Dx_j$ and $H(\mu_j)x_j=\mu_j x_j$. By \eqref{SD} and the bounded resolvents, $\|Y_0\|_\F=\OP(\sqrt t)$, so $X^\top X=I_r-Y_0^\top Y_0=I_r+\OP(t)$. Also $\|\Lambda x_j-\mu_j x_j\|=\oP(1)$ uniformly, since $H(\mu_j)-\Lambda=\oP(1)$.

For $z,w$ in a real interval containing the sample cluster and bounded away from the complementary spectrum, the resolvent identity gives
\[
 D^\top(zI-C)^{-1}(wI-C)^{-1}D
 =\frac{H(z)-H(w)}{w-z}
\]
for $z\ne w$, with the continuous extension $-H'(z)$ at equality. By \eqref{leak}, or integration of the derivative along the interval, uniformly in $z,w$ this is
\begin{equation}\label{twopoint}
 \frac1n\tr[V(zI-V)^{-1}(wI-V)^{-1}]\Lambda+\oP(t).
\end{equation}
The scalar coefficient is $O(t)$. Thus for $i\ne j$, $y_i^\top y_j=\oP(t)$, since $x_i^\top\Lambda x_j=\mu_j x_i^\top x_j+\oP(1)=\oP(1)$. On the diagonal, \eqref{leak}, $x_j^\top\Lambda x_j=\lambda_j+\oP(1)$ and $\mu_j-\lambda_j=\oP(1)$ imply $\|y_j\|^2=B_j+\oP(t)$. Uniform Lipschitz bounds of order $t$ for the scalar traces justify substitution of population for sample eigenvalues. As $r$ is bounded, $Y_0^\top Y_0=\diag(B_j)+\oP(t)$ in operator norm. The eigenvalues of this Gram matrix are the squared sines of the principal angles; Weyl and the identities for projector losses prove the result.
\end{proof}

\section{Excess reconstruction risk}\label{sec:risk}
For a rank-$k$ orthogonal projector $Q$, the population reconstruction risk is $\E\|(I-Q)X\|^2=\tr M-\tr(MQ)$, where the expectation is over a fresh observation. Write $\mathcal R_k=\sum_{j=1}^k\lambda_j-\tr(M\widehat P_k)$ for the excess risk of empirical rank-$k$ PCA. Unlike the norm of the projector error, this weights errors by spectral differences.
\begin{theorem}[Risk of a separated leading subspace]\label{thm:riskr}
Under the hypotheses of Theorem~\ref{thm:angles},
\begin{equation}\label{riskr}\mathcal R_r=\sum_{j=1}^r \lambda_j\Phi_n(\lambda_j)+\oP(t).\end{equation}
Consequently, $\mathcal R_r/\sum_j A_j\to1$ in probability. In the coalescing case $\Lambda\to I_r$ it is asymptotic to $r\Phi_n(1)$, while all squared principal-angle sines are asymptotic to $-\Phi_n'(1)$.
\end{theorem}
\begin{proof}
Use the matrices $X,Y_0$ of the previous proof. With probability tending to one $X$ is invertible and admits the polar decomposition $X=U(I_r-Y_0^\top Y_0)^{1/2}$ for an orthogonal $U$. Since $\|Y_0\|^2=\OP(t)$, $U-X=\OP(t)$, and the eigenvector equations imply $U^\top\Lambda U=\diag(\lambda_j)+\oP(1)$. Indeed, each column of $X$ is approximately an eigenvector of $\Lambda$ at $\mu_j$ and $X^\top X=I_r+\OP(t)$. Hence
\begin{align*}
 \mathcal R_r&=\tr[\Lambda(I_r-XX^\top)]-\tr(VY_0Y_0^\top)\\
 &=\sum_{j=1}^r y_j^\top(\lambda_j I-V)y_j+\oP(t)\\
 &=\sum_{j=1}^r y_j^\top(\mu_j I-C)y_j+\oP(t).
\end{align*}
The last equality follows from norm consistency, $\max_j|\mu_j-\lambda_j|=\oP(1)$ and $\sum_j\|y_j\|^2=\OP(t)$. Substituting the eliminated coordinates, each term in the last sum is $x_j^\top D^\top(\mu_j I-C)^{-1}Dx_j=\lambda_j\Phi_n(\lambda_j)+\oP(t)$ by \eqref{disp}. This proves the expansion.
\end{proof}

For a single principal direction, the reconstruction problem is different when the gap inside the leading block is small. Return to the setting of Section~\ref{sec:leading}, including eight-wise independent coordinates, and $r,K$ bounded, $R\to\infty$, $t\to0$. Let $w_S$ be a leading unit eigenvector of $S$, chosen measurably in case of ties. Put $d_n=\Phi_n(1)$ and $b_n=-\Phi_n'(1)$.
\begin{theorem}[Rank-one risk decomposition]\label{thm:riskone}
Without imposing nondegeneracy or a lower bound on the top population gap,
\begin{equation}\label{riskone}\mathcal R_1=1-w_S^\top\Lambda w_S+d_n+\oP(t).\end{equation}
Moreover,
\begin{equation}\label{riskrate}\mathcal R_1=\OP\left(t+\min\left\{n^{-1/2},(n\delta)^{-1}\right\}\right).\end{equation}
In particular, $\mathcal R_1\to0$ in probability whenever $R=o(n)$, including regimes of inconsistent leading-direction estimation. If $\sqrt n=o(R)$, then $\mathcal R_1/d_n\to1$ in probability. Independently of the internal gap, the fraction of squared norm outside the leading block satisfies
\begin{equation}\label{individualleak}\|y\|^2/\|x\|^2=b_n+\oP(t).\end{equation}
\end{theorem}
\begin{proof}
Use the normalized vector $w=x/\|x\|$ and $q=\|y\|^2/\|x\|^2$ of \eqref{Lrel}. Since $\mu\to1$, $H(\mu)-\Lambda=\oP(1)$, so $w^\top\Lambda w=1+\oP(1)$. Equations \eqref{leak} and \eqref{xy} yield $q=b_n+\oP(t)$, proving \eqref{individualleak}. Write the exact excess risk as
\[
 \mathcal R_1=\frac{1-w^\top\Lambda w+w^\top D^\top(\mu I-C)^{-1}(I-V)(\mu I-C)^{-1}Dw}{1+q}.
\]
The second term in the numerator equals $d_n+\oP(t)$: replace $I-V$ by $\mu I-C$ with error bounded by $o_{\mathbb P}(1)\|D\|^2=\oP(t)$ and use \eqref{disp}. Also $1-w^\top\Lambda w=\oP(1)$ and $q=\OP(t)$, so division by $1+q$ changes the sum by $\oP(t)$.

It remains to replace $w$ by $w_S$ in the leading-block risk. Theorem~\ref{thm:critical} and Davis--Kahan give $\|ww^\top-w_Sw_S^\top\|=\OP(\sqrt t)$. Denote the two rank-one projectors by $P_w,P_S$. By the variational characterization for $S$ and $S+E_n(\mu)$,
\[
 0\le\tr[S(P_S-P_w)]\le\tr[E_n(\mu)(P_w-P_S)]\le2\|E_n(\mu)\|\|P_w-P_S\|.
\]
Consequently $|\tr[\Lambda(P_w-P_S)]|\le2(\|E_n(\mu)\|+\|S-\Lambda\|)\|P_w-P_S\|=\OP(\sqrt R/n)=\oP(t)$. This proves \eqref{riskone}. Finally the variational bound for the leading vector of $\Lambda+F$ gives $1-w^\top\Lambda w\le2\|F\|\ell$. Apply \eqref{event} or its asymptotic version and $\ell\le\min(1,2\|F\|/\delta)$ to obtain \eqref{riskrate}. Since $d_n\asymp t$, the final relative-risk assertion follows.
\end{proof}

The relation between the losses is especially simple in the coalescing case. As $0\preceq V\preceq bI$ for fixed $b<1$, the spectral decomposition of $V$ gives
\begin{equation}\label{compare}\Phi_n(1)\le-\Phi_n'(1)\le\frac{1}{1-b}\Phi_n(1).\end{equation}
Thus the leading displacement of each coalescing eigenvalue, the total reconstruction risk per retained dimension, and the loss of each principal angle are all determined by two values of the same scalar function. These are leading expansions in probability. In particular, the deterministic approximation $\Phi_n$ suffices for these expansions at scale $R/n$, whereas the more accurate random scalar $m$ is necessary in the critical gap argument when higher-order common displacements cannot be ignored.

\section{Examples}\label{sec:examples}
\paragraph{Large displacement and accurate gaps.} Consider Gaussian observations with $r=2$, $V=I_{\lfloor4n^{4/5}\rfloor}/4$, and $\delta=\gamma/\sqrt n$ for a fixed $\gamma>0$. Then $R\asymp n^{4/5}$, $R/n\asymp n^{-1/5}$ and $R/(n\delta)\to\infty$. By Theorem~\ref{thm:transfer}, the common displacement has order $n^{-1/5}$, larger than the population gap. Yet $\sqrt n(\mu_1-\mu_2)$ converges to the two-dimensional Gaussian spacing law in \eqref{testlaw}, before squaring. More precisely $d_n\sim(4/3)n^{-1/5}$, $b_n\sim(16/9)n^{-1/5}$; Theorems~\ref{thm:angles} and \ref{thm:riskr} give both squared principal angles asymptotic to $b_n$ and $\mathcal R_2\sim_{\mathbb P}2d_n$. The leading direction has a nontrivial critical limit, but $\mathcal R_1/d_n\to1$. This example illustrates the difference between eigenvalue displacement, eigenvector loss and reconstruction risk.

\paragraph{Different rates at the same covariance.} Let $r=2$, $O=2^{-1/2}\left(\begin{smallmatrix}1&1\\1&-1\end{smallmatrix}\right)$, and take the leading covariance to be $O\diag(1,1-\delta)O^\top$, with $V=I_{\lfloor4n^{13/20}\rfloor}/4$ and $\delta=n^{-2/5}$. These sequences satisfy $R\delta\to\infty$, $n\delta/R\to0$. For Gaussian observations the leading loss is $L\asP n^{-1/10}$. For independent Rademacher coordinates $Y_1,Y_2$ in the original leading coordinate block, the standardized scores are $p=(Y_1+Y_2)/\sqrt2$ and $q=(Y_1-Y_2)/\sqrt2$, so $pq=0$. Keep the complementary coordinates Gaussian. Then $\omega_{12}=0$ and Theorem~\ref{thm:weighted} gives $L\asP n^{-7/40}$ and $L^2/b_n\to1$. The accuracy of empirical PCA therefore depends on higher moments as well as the covariance.

\paragraph{Failure of deterministic matching scales.} In the rotated Rademacher example, take $V=I_{\lfloor4n^{3/4}\rfloor}/4$ and $\delta=4/\sqrt n$. Since $p^2-1=Y_1Y_2$ and $q^2-1=-Y_1Y_2$, Theorem~\ref{thm:critical} yields $L^2\Rightarrow\one_{\{4+2Z<0\}}$ for a standard normal $Z$. The limiting mass at one is $p_0=\PP(Z<-2)\simeq0.02275<1/16$. Fix $0<\epsilon<p_0$. No deterministic sequence $a_n'>0$ and positive constants $c,C$ can simultaneously satisfy $\PP(L\le Ca_n')\ge1-\epsilon$ and $\PP(L\ge ca_n')\ge1/16$ for all sufficiently large $n$. A subsequence with $a_n'\to0$ violates the first inequality by testing at $L>1/2$. Otherwise $\liminf a_n'>0$, and the second inequality fails by testing at any fixed positive continuity threshold below $\min(1,c\liminf a_n')$. The example has $\omega_{12}=0$, outside the lower-bound assumptions of Theorem~\ref{thm:tv}. The random comparison of Corollary~\ref{cor:random} remains valid.

\paragraph{Consistency outside the earlier sample-size restriction.} For Gaussian observations with $r=2$, $V=I_{\lfloor4n^{4/5}\rfloor}/4$ and $\delta=n^{-3/10}$, one has $R/(n\delta)\asymp n^{1/10}\to\infty$ but $L\asP n^{-1/10}$. This is in the consistent part of the open regime $r/\delta<R$, $n\le R/\delta$. More generally, if $R\asymp n^\alpha$ and $\delta\asymp n^{-\beta}$ with $r$ bounded, the interior of that part is $\alpha>\beta$, $\alpha+\beta>1$, $\alpha<1$, $\beta<1/2$.

\section*{Acknowledgments}
The first author used OpenAI ChatGPT to assist with the exploration and development of mathematical arguments, checking of proofs, literature review, writing, revision and proofreading of the manuscript. No numerical experiments or external data were used. The authors take responsibility for the correctness, originality and presentation of the work.

\end{document}